\documentclass[12pt,oneside]{amsart}

\usepackage{fullpage}
\usepackage{amsmath,amssymb,amsthm}
\usepackage{mathtools}
\usepackage{xcolor}
\usepackage[colorlinks=true,linkcolor=blue,citecolor=blue,urlcolor=blue]{hyperref}
\usepackage{todonotes}

\newtheorem{theorem}{Theorem}[section]
\newtheorem{proposition}[theorem]{Proposition}
\newtheorem{lemma}[theorem]{Lemma}
\newtheorem{corollary}[theorem]{Corollary}

\theoremstyle{definition}
\newtheorem{definition}[theorem]{Definition}
\newtheorem{question}[theorem]{Question}

\theoremstyle{remark}
\newtheorem{remark}[theorem]{Remark}

\newcommand{\WP}{\operatorname{WP}}
\newcommand{\MP}{\operatorname{MP}}
\newcommand{\St}{\operatorname{St}}
\newcommand{\Aut}{\operatorname{Aut}}
\newcommand{\Sym}{\operatorname{Sym}}
\newcommand{\Gri}{\mathcal{G}}
\newcommand{\be}{\mathrm e}
\newcommand{\Z}{\mathbb Z}

\title{Time and space complexity of subgroup membership in the Grigorchuk group and torsion GGS-groups}

\author{Dmytro Savchuk}
\address{Department of Mathematics and Statistics,
University of South Florida,
Tampa, FL 33620, USA}
\email{savchuk@usf.edu}

\author{Alexander Ushakov}
\address{Department of Mathematical Sciences,
Stevens Institute of Technology,
Hoboken, NJ 07030, USA}
\email{aushakov@stevens.edu}

\begin{document}

\begin{abstract}
We prove that membership in every fixed finitely
generated subgroup of the first Grigorchuk group
is decidable in deterministic linear time and,
alternatively, in deterministic logarithmic space. Similarly, for torsion GGS-groups we show that 
the subgroup membership problem is decidable in deterministic time $O(n\log n)$ and,
alternatively, in deterministic logarithmic space. More generally, we show that membership in a fixed
virtually block subgroup of a finitely generated
self-replicating group admits a nonadaptive
reduction to a constant number of instances
of the word problem in the ambient group.
The resulting instances have length linear
in the input length, and the reduction can be
performed in deterministic linear time or
deterministic logarithmic space.

Our results for the first Grigorchuk group and torsion GGS-groups follow
by combining this reduction with the structural
theorem of Francoeur, Grigorchuk, Leemann, and
Nagnibeda and known complexity bounds for the
word problem.
\end{abstract}



\maketitle

\section{Introduction}

The membership problem, also known as the generalized
word problem, is one of the fundamental algorithmic
problems in group theory.
Given a finitely generated group $G$ and a finitely
generated subgroup $H\leq G$, the problem asks whether
an element of $G$, represented by a word over a fixed
generating set of $G$, belongs to $H$.
In the uniform version of the problem, a finite
generating set for $H$ is also part of the input.

The first Grigorchuk group $\Gri$ constructed in~\cite{grigorch:burnside} is a finitely
generated infinite torsion group of intermediate
growth acting on the rooted binary tree.
Its recursive structure provides a natural framework
for the study of algorithmic problems and has been
exploited to obtain efficient algorithms for several
classical decision problems. The paper~\cite{grigorch:solved} surveys main properties of this group and discusses various open problems around it. 

The first Grigorchuk group served as a prototype for the class of branch groups, introduced by Grigorchuk in~\cite{grigorch:branch}. We refer the reader to~\cite{BGS2003} for the history and basic properties of groups in this class. The membership problem in these groups has been studied primarily from the standpoint of decidability.
Grigorchuk and Wilson~\cite{GW2003} established
decidability of the uniform membership problem
in the first Grigorchuk group.
Garrido~\cite{Gar2016} subsequently obtained an
analogous result for the Gupta--Sidki $3$-group~\cite{gupta_s:pgroups}.
More recently, Francoeur and Leemann~\cite{FL2025}
established subgroup separability for all torsion
GGS-groups, yielding decidability of the uniform
membership problem in these groups.
These results rely on structural properties of
finitely generated subgroups of branch groups.

Much less is known about the computational complexity
of the membership problem in branch groups.
Bishop, D'Angeli, Matucci, Nagnibeda, Perego, and
Rodaro~\cite{BDMNPR2026} recently investigated the
language-theoretic complexity of membership in
stabilizers of eventually periodic rays in bounded
automata groups.
In this paper, we investigate a different aspect
of the problem, namely, the time and space
complexity of membership in fixed finitely
generated subgroups.

The word problem in $\Gri$ is known to admit
algorithms with particularly low computational
complexity.
Garzon and Zalcstein~\cite{GZ1991} established
its decidability in deterministic logarithmic
space.
More generally, Bartholdi, Figelius, Lohrey,
and Wei{\ss}~\cite[Proposition~11]{BFLW2020}
showed that the word problem in every finitely
generated contracting self-similar group is
decidable in deterministic logarithmic space.
Furthermore, Modi, Seedhom, and the second author~\cite{MSU2021} established a deterministic
linear-time algorithm for the conjugacy problem,
and hence for the word problem, in $\Gri$.
To the best of our knowledge, analogous complexity
bounds have not previously been established for
membership in arbitrary fixed finitely generated
subgroups of $\Gri$.

The first result of this paper is the following.

\begin{theorem}\label{thm:main}
Let $H$ be a fixed finitely generated subgroup
of the first Grigorchuk group $\Gri$.
Then the membership problem $\MP(\Gri,H)$
is decidable:
\begin{enumerate}
\item[(i)] in deterministic linear time;
\item[(ii)] in deterministic logarithmic space.
\end{enumerate}
\end{theorem}

Another class of groups that we analyze in this paper is the class of GGS-groups that was introduced and studied from the early 1990s with the term initially introduced by Baumslag in~\cite{baumslag:topics93}. It has its origins in the works of Grigorchuk~\cite{grigorch:burnside}, and generalizes the second Grigorchuk group and the class of Gupta-Sidki $p$-groups~\cite{gupta_s:burnside}. GGS-groups often share common unusual properties with Grigorchuk and Gupta-Sidki groups, such as being infinite finitely generated periodic groups, just infinite, or branch~\cite{vovkivsky:infinite_torsion_groups00,BGS2003}.
Moreover, all GGS-groups are generated by bounded automata (in the sense of Sidki~\cite{sidki:acyclic}), thus by Bondarenko's result~\cite{bondarenko:the_word_problem_and_growth_of_groups25} they admit deterministic algorithm solving the word problem in time $O(n\log n)$. The second result of this paper is the next theorem.

\begin{theorem}\label{thm:GGS}
Let $H$ be a fixed finitely generated subgroup
of an infinite torsion GGS-group $G_{\be}$ acting on a $p$-ary rooted tree for some prime $p$, defined by a non-zero vector $\be\in\mathbb F_p^{p-1}$.
Then the membership problem $\MP(G_{\be},H)$
is decidable:
\begin{enumerate}
\item[(i)] in deterministic time $O(n\log n)$;
\item[(ii)] in deterministic logarithmic space.
\end{enumerate}
\end{theorem}

Our approach relies on the structural theory of
finitely generated subgroups of branch groups.
The notion of a block subgroup goes back to
Grigorchuk and Nagnibeda~\cite{GN2008}; see~\cite{FGLN2024}
for its history.
Further progress toward understanding the structure
of finitely generated subgroups of branch groups
was made by Grigorchuk, Leemann, and Nagnibeda~\cite{GLN2021}.
Recently, Francoeur, Grigorchuk, Leemann, and
Nagnibeda~\cite{FGLN2024} established the block
subgroup theorem for a more general class of branch
groups, including the first Grigorchuk group and torsion GGS-groups. 

The main observation underlying our algorithm is
that membership in a block subgroup can be
characterized by a finite collection of conditions
on the action and sections of the input element
at fixed vertices.
These conditions consist of stabilizer tests,
membership tests in finite-index subgroups,
and equations relating sections via fixed
isomorphisms.
The stabilizer and finite-index membership tests
can be performed by finite automata, whereas
the section equations can be reduced to instances
of the word problem.

The key computational ingredients are efficient
algorithms for computing sections at fixed
vertices and evaluating fixed homomorphisms
defined on finite-index subgroups.
Using these algorithms, we establish a general
reduction from membership in a fixed virtually
block subgroup of a finitely generated
self-replicating group to a constant number
of instances of the word problem in the
ambient group.
The reduction is nonadaptive, produces instances
of length linear in the input length, and can
be performed in deterministic linear time or,
alternatively, in deterministic logarithmic space.

Consequently, both time and space
complexity of the word problem for $\Gri$ and torsion GGS-groups are inherited by
the membership problem in fixed virtually block
subgroups.
Theorems~\ref{thm:main} and~\ref{thm:GGS} follow by combining this
general reduction with the structural theorem
of Francoeur, Grigorchuk, Leemann, and Nagnibeda~\cite{FGLN2024} and the known complexity bounds for the word problem in $\Gri$~\cite{GZ1991,BFLW2020,MSU2021} and in groups generated by bounded automata in~\cite{bondarenko:the_word_problem_and_growth_of_groups25}.

\section{Preliminaries}\label{se:preliminaries}

We recall the basic terminology concerning groups
acting on rooted trees, introduce the notions of
diagonal block subgroups and block subgroups,
and state the structural theorem that underlies
our application to the first Grigorchuk group.
For a detailed account of branch groups,
we refer the reader to~\cite{BGS2003}.

\subsection{Sections and self-replicating groups}

Let $X$ be a finite alphabet with $|X|\geq 2$.
We identify the vertices of the regular rooted
tree $X^\ast$ with finite words over $X$.
The root is the empty word $\varepsilon$,
and for every $v\in X^\ast$ and $x\in X$,
the vertices $v$ and $vx$ are joined by an edge.
The set $X^n$ constitutes the $n$th level of
the tree.

For $g\in\Aut(X^\ast)$ and $v\in X^\ast$,
the \emph{section} of $g$ at $v$, denoted by
$g|_v$, is the unique automorphism of $X^\ast$
satisfying
\[
g(vw)=g(v)g|_v(w)
\qquad
\text{for every }w\in X^\ast.
\]
Sections satisfy the identities
\[
(gh)|_v=g|_{h(v)}h|_v
\quad\text{and}\quad
(g|_v)|_w=g|_{vw},
\]
where we adopt the left action convention under which $gh(v)=g(h(v))$.

A subgroup $G\leq\Aut(X^\ast)$ is called
\emph{self-similar} if
\[
g|_v\in G
\qquad
\text{for all }g\in G,\ v\in X^\ast.
\]
For a subset $V\subseteq X^\ast$, denote by
$\St_G(V)$ its pointwise stabilizer in $G$. For example, the group $\St_G(X)$ represents the stabilizer of the first level of the tree $X^*$ in $G$.
For a single vertex $v$, we write $\St_G(v)$
instead of $\St_G(\{v\})$.
If $G$ is self-similar, then for every vertex
$v\in X^\ast$ the section map
\[
\varphi_v\colon\St_G(v)\longrightarrow G,
\qquad
g\longmapsto g|_v,
\]
is a homomorphism.

A self-similar group $G$ is called
\emph{self-replicating} if it acts transitively
on the first level of $X^\ast$ and the section
homomorphism $\varphi_v$ is surjective for
every vertex $v\in X^\ast$.

For a vertex $v\in X^\ast$, the
\emph{rigid stabilizer} $\operatorname{Rist}_G(v)$
consists of those elements of $G$ that fix
every vertex outside the subtree $vX^\ast$.
For $n\geq 0$, the rigid stabilizer of the
$n$th level is the subgroup
\[
\operatorname{Rist}_G(n)
=
\prod_{v\in X^n}\operatorname{Rist}_G(v).
\]
A group $G\leq\Aut(X^\ast)$ is called a
\emph{branch group} if it acts transitively
on every level of $X^\ast$ and
$\operatorname{Rist}_G(n)$ has finite index
in $G$ for every $n\geq 0$.

A finite subset $V\subseteq X^\ast$ is called
an \emph{antichain} if its elements are
pairwise incomparable with respect to the
prefix order.
An antichain $T\subseteq X^\ast$ is called
a \emph{transversal} if every infinite ray
in $X^\ast$ contains exactly one vertex of $T$.

Every finite antichain can be extended to a
finite transversal.
Indeed, if $V$ is a nonempty finite antichain
and
\[
m=\max\{|v|:v\in V\},
\]
then
\[
T=V\sqcup
\{u\in X^m:
  \text{no element of $V$ is a prefix of $u$}\}
\]
is a transversal containing $V$.
If $V=\varnothing$, we may take
$T=\{\varepsilon\}$.

If $G$ is self-similar, then for every
transversal $T$, the section homomorphism
\[
\varphi_T\colon\St_G(T)\longrightarrow G^T,
\qquad
g\longmapsto (g|_v)_{v\in T},
\]
is injective.
Indeed, every vertex of $X^\ast$ is comparable
in the prefix order with some vertex of $T$.
An element of $\St_G(T)$ fixes every ancestor
of every vertex in $T$.
If, in addition, its sections at all vertices
of $T$ are trivial, it also fixes every
descendant of every vertex in $T$.
Consequently, it fixes every vertex of $X^\ast$.

\subsection{Block subgroups}

We recall the notions of diagonal block subgroups
and block subgroups from
\cite[Definitions~5.1 and~5.4]{FGLN2024},
specialized to self-replicating groups.

\begin{definition}
Let $G\leq\Aut(X^\ast)$ be a self-replicating
group and let $V\subseteq X^\ast$ be a nonempty
finite antichain.
A subgroup $D\leq G$ is called a
\emph{diagonal block subgroup supported at $V$}
if the following conditions hold:
\begin{enumerate}
\item
Every element of $D$ fixes all vertices
in $V$ and all vertices that are not descendants of vertices
in $V$.

\item
For every $v\in V$, the section homomorphism
\[
\varphi_v|_D\colon D\longrightarrow G
\]
is an isomorphism onto a finite-index
subgroup $L_v=\varphi_v(D)$ of $G$.
\end{enumerate}
\end{definition}

The first condition specifies the support of $D$,
whereas the second describes its action on each
supporting subtree and ensures that the actions
on different supporting subtrees are determined
by one another.

More precisely, fix a vertex $u\in V$.
For every $v\in V$, the map
\[
\alpha_v
=
(\varphi_v|_D)\circ(\varphi_u|_D)^{-1}
:
L_u\longrightarrow L_v
\]
is an isomorphism, and every $d\in D$ satisfies
\[
d|_v=\alpha_v(d|_u).
\]
Thus, under the section homomorphism
\[
\varphi_V\colon\St_G(V)\longrightarrow G^V,
\]
the subgroup $D$ is mapped isomorphically onto
the generalized diagonal subgroup
\[
\varphi_V(D)
=
\{(\alpha_v(h))_{v\in V}:h\in L_u\}.
\]
In particular, an element of $D$ is uniquely
determined by its section at any single
vertex of $V$.

\begin{definition}
Let $G\leq\Aut(X^\ast)$ be a self-replicating
group.
A subgroup $B\leq G$ is called a
\emph{block subgroup} if there exist a finite
antichain partitioned into nonempty subsets
\[
V=V_1\sqcup\cdots\sqcup V_k
\]
and diagonal block subgroups $D_1,\ldots,D_k$,
where $D_i$ is supported at $V_i$, such that
$B$ is the internal direct product
\[
B=D_1\times\cdots\times D_k.
\]
We also regard the trivial subgroup as a
block subgroup.

A subgroup $H\leq G$ is called
\emph{virtually a block subgroup} if it contains
a block subgroup of finite index.
\end{definition}

\subsection{Structural properties of finitely generated subgroups}

We now introduce two properties of groups acting
on rooted trees that, together with the branch
and self-replication properties, ensure that
every finitely generated subgroup is virtually
a block subgroup.

\begin{definition}[{\cite[Definitions~5.7 and~5.8]{FGLN2024}}]
Let $G\leq\Aut(X^\ast)$ be a finitely generated
self-replicating group.
A collection $\mathcal C$ of subgroups of $G$
is called \emph{inductive} if it satisfies
the following conditions:
\begin{enumerate}
\item
$\{1\},G\in\mathcal C$.

\item
If $H\leq L\leq G$, $[L:H]<\infty$,
and $H\in\mathcal C$, then $L\in\mathcal C$.

\item
If $H\leq\St_G(X)$ is finitely generated
and $\varphi_x(H)\in\mathcal C$ for every
$x\in X$, then $H\in\mathcal C$.
\end{enumerate}
The group $G$ is said to have the
\emph{subgroup induction property} (SIP)
if every inductive collection of subgroups
of $G$ contains all finitely generated
subgroups of $G$.
\end{definition}

The subgroup induction property provides an
induction principle for establishing properties
of finitely generated subgroups by passing to
finite-index extensions and considering sections
of subgroups of the first-level stabilizer.

\begin{definition}[{\cite[Definition~4.1]{FGLN2024}}]
The action of a group $G\leq\Aut(X^\ast)$
on $X^\ast$ is called \emph{tree-primitive}
if, for every $n\geq 0$, every $G$-invariant
partition of $X^n$ is of the form
\[
\{vX^{n-m}:v\in X^m\}
\]
for some $0\leq m\leq n$.
\end{definition}

In other words, the only invariant partitions
of a level are those induced by the rooted
tree structure.

The following structural theorem of Francoeur,
Grigorchuk, Leemann, and Nagnibeda is the main
algebraic ingredient in our application to
the first Grigorchuk group and torsion GGS-groups.

\begin{theorem}[{\cite[Theorem~6.13]{FGLN2024}}]
\label{thm:structure}
Let $G\leq\Aut(X^\ast)$ be a finitely generated,
self-replicating branch group with the subgroup
induction property.
Suppose that $G$ acts tree-primitively on $X^\ast$.
Then every finitely generated subgroup of $G$
is virtually a block subgroup.
\end{theorem}

The first Grigorchuk group satisfies all the
hypotheses of Theorem~\ref{thm:structure}:
it is a finitely generated, self-replicating
branch group~\cite{BGS2003}, has the subgroup
induction property~\cite[Theorem~3]{GW2003}, and acts
tree-primitively on the rooted binary tree
\cite[Corollary~4.6]{FGLN2024}.
Consequently, every finitely generated subgroup
of $\Gri$ contains a block subgroup of finite
index.

The same is true for torsion GGS-groups: each of them is a finitely generated, self-replicating (in fact, Uria-Albizuri showed that a stronger property of being super strongly self-replicating holds for these groups~\cite[Proposition~5.1]{UriaAlbizuri:Fractality2016})
branch group~\cite[Lemma~3.2]{fernandez-alcober_z:GGS-groups_order_of_congruence_quotients14}, has the subgroup
induction property~\cite[Theorem~4.23]{FL2025}, and acts
tree-primitively on the rooted $p$-ary tree
\cite[Corollary~4.7]{FGLN2024}.
Consequently, every finitely generated subgroup
of each torsion GGS-group contains a block subgroup of finite index.

For a discussion of the role of the individual
hypotheses in Theorem~\ref{thm:structure},
we refer the reader to
\cite[Remark~6.16]{FGLN2024}.

\section{Computational preliminaries}

Throughout this section, let $G$ be a finitely
generated group with a fixed finite symmetric
generating set $S$.
The \emph{word problem} in $G$ is the language
\[
\WP(G)=\{w\in S^\ast:w=_G 1\}.
\]
For a fixed subgroup $H\leq G$, the \emph{membership
problem} for $H$ in $G$ is the language
\[
\MP(G,H)=\{w\in S^\ast:w\in_G H\}.
\]

All complexity estimates are with respect to
deterministic multitape Turing machines.
We denote the input length by $n$ and assume
that $n\geq1$, since the empty word can be
handled separately.

For space complexity, we adopt the standard
model with a read-only input tape and separate
work tapes.
Transducers are additionally equipped with
a write-only output tape.
Only the space used on the work tapes is
counted toward the space complexity.

Operations on fixed finite sets, such as
transitions in fixed finite automata and
substitutions of individual letters by fixed
words, can be performed in constant time
using constant working space.

An oracle reduction is called \emph{nonadaptive}
if all oracle queries are determined by the
input alone, independently of the oracle answers.
In this paper, we consider nonadaptive oracle
reductions in which the number of queries is
bounded by a constant independent of the input
length.

\subsection{Computing sections}

The recursive structure of self-similar groups
allows us to reduce questions about an element
to questions about its sections.
The following lemma shows that the action and
sections of an element at a fixed finite set
of vertices can be computed efficiently.

\begin{lemma}\label{lem:sections}
Let $G\leq\Aut(X^\ast)$ be a finitely generated
self-similar group and let $V\subseteq X^\ast$
be a fixed finite set.
Given a word $w\in S^\ast$ of length $n$,
one can compute, for every $v\in V$,
\begin{enumerate}
\item[(i)] the image $w(v)$;
\item[(ii)] a word over $S$ representing
the section $w|_v$.
\end{enumerate}
The resulting section words have length $O(n)$.
The computation can be performed in deterministic
linear time using constant working space.
\end{lemma}

\begin{proof}
Since $V$ is fixed and finite, it suffices
to establish the assertion for a single
vertex $v\in V$.

Put $m=|v|$.
By self-similarity of $G$, for every $s\in S$
and $u\in X^m$, we may fix a word
$\rho(s,u)\in S^\ast$ representing $s|_u$.
Since $S$ and $X^m$ are fixed finite sets,
the quantity
\[
C_m=\max\{|\rho(s,u)|:
          s\in S,\ u\in X^m\}
\]
is independent of the input word.

Let $w=s_1\cdots s_n$ and define vertices
$u_0,\ldots,u_n\in X^m$ recursively by
\[
u_n=v,
\qquad
u_{j-1}=s_j(u_j)
\quad(j=n,\ldots,1).
\]
Then $w(v)=u_0$, and repeated application
of the section identity yields
\[
w|_v
=
s_1|_{u_1}\cdots s_n|_{u_n}.
\]
Consequently, the word
\[
W=\rho(s_1,u_1)\cdots\rho(s_n,u_n)
\]
represents $w|_v$ and satisfies
\begin{equation}\label{eq:length-bound}
|W|\leq C_mn.
\end{equation}

The algorithm proceeds in two passes over
the input word.
During the first pass, we scan the input
from right to left, computing the successive
vertices $u_n,u_{n-1},\ldots,u_0$ while
maintaining only the current vertex.
At the end of this pass, we obtain the
image $w(v)=u_0$.

Since each generator acts as a permutation
of $X^m$, the defining recurrence can be
reversed:
\[
u_j=s_j^{-1}(u_{j-1})
\qquad(j=1,\ldots,n).
\]
Thus, during the second pass, we scan the
input from left to right, starting with
$u_0$.
At each step, we compute $u_j$ from
$u_{j-1}$ and $s_j$, and output the fixed
word $\rho(s_j,u_j)$.
This produces $W$ in the correct order
without storing it explicitly.
All transitions and output words are given
by fixed finite tables.
Hence each step requires constant time
and constant working space.
Both passes therefore take linear time
and use constant working space.

Finally, since $V$ is fixed, performing
these computations for all vertices in $V$
preserves both complexity bounds.
\end{proof}

In particular, for every fixed vertex $v\in X^\ast$,
the computation of a word representing the
section $w|_v$ can be implemented by a
deterministic two-way finite-state transducer.

\subsection{Homomorphisms on finite-index subgroups}

Our membership algorithm will require comparing
sections of an element via fixed homomorphisms
defined on finite-index subgroups of $G$.
The following lemma shows that such homomorphisms
can be evaluated efficiently using Schreier
rewriting.

\begin{lemma}\label{lem:homomorphism}
Let $G$ be a group generated by a finite generating set $S$ and let $L\leq G$ be a fixed finite-index subgroup. Let also $\alpha\colon L\longrightarrow G$ be a fixed
homomorphism.
There exists a deterministic algorithm that,
given a word $w\in S^\ast$ of length $n$,
decides whether $w\in_G L$ and, if so, produces
a word over $S$ of length $O(n)$ representing
the image under $\alpha$ of the element
represented by $w$.

The algorithm runs in linear time and uses
constant working space.
\end{lemma}

\begin{proof}
Fix a right Schreier transversal $R$ for $L$
in $G$, containing the identity.
For every $g\in G$, denote by $\overline{g}$
the unique representative in $R$ of the
right coset $Lg$.

By Schreier's lemma, the set
\[
Y=
\{rs\overline{rs}^{-1}:
  r\in R,\ s\in S\}
\]
is a finite generating set of $L$.
For every $y\in Y$, fix a word $p_y\in S^\ast$
representing $\alpha(y)$.

Let $w=s_1\cdots s_n$.
Starting with $r_0=1$, define
\[
r_j=\overline{r_{j-1}s_j}
\qquad(j=1,\ldots,n).
\]
Then $r_j$ is the representative of the
right coset $Ls_1\cdots s_j$.
In particular, $w\in_G L$ if and only if
$r_n=1$.

For every $j=1,\ldots,n$, put
\[
y_j=r_{j-1}s_jr_j^{-1}\in Y.
\]
By construction,
\[
y_1\cdots y_n=_G wr_n^{-1}.
\]
Thus, if $r_n=1$, then
\[
w=_G y_1\cdots y_n,
\]
and the word
\[
W=p_{y_1}\cdots p_{y_n}
\]
represents the image under $\alpha$ of the
element represented by $w$.
Moreover,
\[
|W|\leq n\max_{y\in Y}|p_y|=O(n),
\]
since the words $p_y$ are fixed.

The algorithm proceeds in two passes over
the input word.
During the first pass, it computes the
successive representatives $r_j$, maintaining
only the current representative, and rejects
if $r_n\neq 1$.
Otherwise, during the second pass, it repeats
the computation of the representatives and,
at each step, outputs the word $p_{y_j}$
corresponding to the Schreier generator
$y_j=r_{j-1}s_jr_j^{-1}$.

Since $R$, $S$, and $Y$ are fixed finite sets,
the transitions
\[
(r,s)\longmapsto\overline{rs}
\]
and the corresponding output words
\[
(r,s)\longmapsto p_{rs\overline{rs}^{-1}}
\]
can be encoded by fixed finite tables.
Each step therefore requires constant time
and constant working space.

Consequently, both passes take linear time
and require only constant working space.
\end{proof}

The algorithm in Lemma~\ref{lem:homomorphism}
does not require solving the word problem
in $G$.
Indeed, all transitions in the finite Schreier
coset graph, together with the words representing
the images of the Schreier generators under
$\alpha$, are incorporated into the algorithm
as fixed data.
In particular, the algorithm can be implemented
by a deterministic two-way finite-state
transducer.

\section{Membership in block subgroups}

Let $G\leq\Aut(X^\ast)$ be a finitely generated
self-replicating group with a fixed finite
symmetric generating set $S$.
Fix a nontrivial block subgroup
\[
B=D_1\times\cdots\times D_k\leq G,
\]
where $D_i$ is a diagonal block subgroup
supported at $V_i$, and
\[
V=V_1\sqcup\cdots\sqcup V_k
\]
is a finite antichain.
Extend $V$ to a finite transversal
\[
T=V\sqcup U.
\]
For every $i=1,\ldots,k$, choose a distinguished
vertex $v_i\in V_i$ and put
\[
L_i=\varphi_{v_i}(D_i).
\]
By the definition of a diagonal block subgroup,
each $L_i$ has finite index in $G$.
For every $v\in V_i$, let
\[
\alpha_{i,v}\colon L_i\longrightarrow\varphi_v(D_i)
\]
be the isomorphism defined by
\[
\alpha_{i,v}
=
(\varphi_v|_{D_i})
\circ
(\varphi_{v_i}|_{D_i})^{-1}.
\]
The following lemma translates membership in $B$
into conditions on finitely many sections.

\begin{lemma}\label{lem:block-membership}
An element $g\in G$ belongs to $B$ if and only
if the following conditions hold:
\begin{enumerate}
\item[(i)]
$g\in\St_G(T)$;

\item[(ii)]
$g|_u=1$ for every $u\in U$;

\item[(iii)]
$g|_{v_i}\in L_i$ for every $i=1,\ldots,k$;

\item[(iv)]
$g|_v=\alpha_{i,v}(g|_{v_i})$
for every $i=1,\ldots,k$ and every $v\in V_i$.
\end{enumerate}
\end{lemma}

\begin{proof}
$(\Rightarrow)$
Suppose first that $g\in B$.
Then there exist elements $d_i\in D_i$ such that
\[
g=d_1\cdots d_k.
\]
Since the supports of the subgroups $D_i$ are
pairwise disjoint, we have
\[
g|_v=d_i|_v
\qquad(v\in V_i)
\]
and
\[
g|_u=1
\qquad(u\in U).
\]
Moreover, $g$ fixes $T$ pointwise.
For every $i$, we have
\[
g|_{v_i}=d_i|_{v_i}\in L_i,
\]
and, by the definition of $\alpha_{i,v}$,
\[
g|_v
=d_i|_v
=\alpha_{i,v}(d_i|_{v_i})
=\alpha_{i,v}(g|_{v_i})
\]
for every $v\in V_i$.
Thus conditions (i)--(iv) hold.

$(\Leftarrow)$
Conversely, suppose that conditions (i)--(iv)
hold.
For every $i$, condition (iii) implies the
existence of a unique element $d_i\in D_i$
such that
\[
d_i|_{v_i}=g|_{v_i}.
\]
By condition (iv), for every $v\in V_i$,
\[
d_i|_v
=
\alpha_{i,v}(d_i|_{v_i})
=
\alpha_{i,v}(g|_{v_i})
=
g|_v.
\]

Put
\[
d=d_1\cdots d_k\in B.
\]
Since the supports of the factors are disjoint,
we obtain
\[
d|_v=g|_v
\qquad(v\in V).
\]
Furthermore, condition (ii) implies that
\[
d|_u=1=g|_u
\qquad(u\in U).
\]
Therefore
\[
d|_v=g|_v
\qquad(v\in T).
\]

Both $d$ and $g$ belong to $\St_G(T)$.
Since the section homomorphism
\[
\varphi_T\colon\St_G(T)\longrightarrow G^T
\]
is injective, we conclude that $g=d\in B$.
\end{proof}

\begin{proposition}\label{prop:block-complexity}
Let $B$ be a fixed block subgroup of a finitely
generated self-replicating group $G$.
There exists a deterministic algorithm that
reduces membership in $B$ to a constant number
of instances of the word problem in $G$.
The reduction takes linear time, and the lengths
of the resulting instances are bounded linearly
in the length of the input word.
\end{proposition}

\begin{proof}
If $B$ is trivial, then $\MP(G,B)=\WP(G)$.
Hence we may assume that $B$ is nontrivial.

Let $w\in S^\ast$ be an input word of length $n$
representing an element $g\in G$.
We verify the conditions of
Lemma~\ref{lem:block-membership}.
By Lemma~\ref{lem:sections}, we can decide in
time $O(n)$ whether $g$ fixes $T$ pointwise
and compute, for every $v\in T$, a word
$w_v\in S^\ast$ representing $g|_v$.
By the same argument as in \eqref{eq:length-bound},
there exists a constant $C_1>0$, independent of
the input word $w$, such that
\[
|w_v|\leq C_1n
\qquad\text{for every }v\in T.
\]
If $g$ does not fix $T$ pointwise,
then condition~(i) fails, and we reject $w$.

For every $i=1,\ldots,k$, apply
Lemma~\ref{lem:homomorphism} to determine
whether $w_{v_i}$ represents an element of
$L_i$.
If any of these tests fails, 
then condition~(iii) fails, and
we reject $w$.

Otherwise, for every $i$ and every
$v\in V_i\setminus\{v_i\}$, we compute a word
$z_{i,v}\in S^\ast$ representing
\[
\alpha_{i,v}(g|_{v_i}).
\]
By Lemma~\ref{lem:homomorphism}, there exists
a constant $C_2$ such that
\[
|z_{i,v}|\leq C_2n.
\]
All the preceding computations take linear
time, since the sets $T,V_1,\ldots,V_k$ and
the homomorphisms $\alpha_{i,v}$ are fixed.

It remains to verify conditions (ii) and (iv)
of Lemma~\ref{lem:block-membership}.
These conditions hold if and only if all of the
following equations are satisfied:
\begin{itemize}
\item
$w_u=_G 1$ for every $u\in U$;
\item
$w_vz_{i,v}^{-1}=_G 1$ for every
$i\in\{1,\ldots,k\}$ and every
$v\in V_i\setminus\{v_i\}$.
\end{itemize}
The total number of equations is
\[
|U|+\sum_{i=1}^k(|V_i|-1)
=
|T|-k,
\]
which is independent of $n$.
Furthermore, every equation is an instance
of the word problem in $G$ of length at most
\[
(C_1+C_2)n.
\]

By Lemma~\ref{lem:block-membership}, the input
word represents an element of $B$ if and only
if all preprocessing tests succeed and all
the resulting word problem instances have
positive answers.
This completes the proof.
\end{proof}

\section{Membership in virtually block subgroups}

We now extend the reduction established in
Proposition~\ref{prop:block-complexity} to subgroups
containing a block subgroup of finite index.

\begin{theorem}\label{thm:reduction}
Let $G\leq\Aut(X^\ast)$ be a finitely generated
self-replicating group and let $H\leq G$ be
a fixed virtually block subgroup.
Then $\MP(G,H)$ admits a nonadaptive oracle
reduction to $\WP(G)$ satisfying the following
properties:
\begin{enumerate}
\item[(i)]
The number of oracle queries is bounded by a
constant independent of the input length.

\item[(ii)]
The length of each oracle query is bounded
linearly in the input length.

\item[(iii)] The reduction can be implemented by a
deterministic two-way finite-state transducer and,
in particular, can be performed in linear time
using constant working space.
\end{enumerate}
\end{theorem}

\begin{proof}
Let $B\leq H$ be a block subgroup of finite
index in $H$.
Fix a left transversal $\{h_1,\ldots,h_r\}$
for $B$ in $H$ and words
$p_1,\ldots,p_r\in S^\ast$ representing
$h_1,\ldots,h_r$, respectively.
Since
\[
H=\bigsqcup_{j=1}^r h_jB,
\]
for every $g\in G$ we have
\[
g\in H
\quad\Longleftrightarrow\quad
h_j^{-1}g\in B
\text{ for some }j\in\{1,\ldots,r\}.
\]

Let $w\in S^\ast$ be an input word of length $n$.
For each $j=1,\ldots,r$, apply the reduction
from Proposition~\ref{prop:block-complexity}
to the word
\[
w_j=p_j^{-1}w.
\]
The element represented by $w$ belongs to $H$
if and only if, for at least one index $j$,
the preprocessing tests succeed and all the
corresponding word problem instances have
positive answers.
Since the construction of these instances does
not depend on any oracle answers, the resulting
reduction is nonadaptive.

\medskip\noindent
\emph{Time complexity.}
Since $H$ and $B$ are fixed, the index $r=[H:B]$
and the words $p_1,\ldots,p_r$ are independent
of the input.
In particular, $|w_j|=n+O(1)$ for every $j$.
By Proposition~\ref{prop:block-complexity},
each application of the block subgroup reduction
requires $O(n)$ preprocessing time and produces
at most a constant number of word problem
instances, each of length $O(n)$.
As the number of applications is constant,
the same bounds hold for the entire reduction.

\medskip
\noindent
\emph{Transducer implementation.}
By Lemmas~\ref{lem:sections} and~\ref{lem:homomorphism},
section computations and evaluations of fixed
homomorphisms can be implemented by deterministic
two-way finite-state transducers.
The same holds for the remaining preprocessing
operations, including word inversion, prefixing
by fixed words, and membership tests in fixed
finite-index subgroups.

Deterministic two-way finite-state transductions
are closed under composition~\cite{CJ1977}.
Moreover, finitely many such transductions can be
performed successively on the same input, with
their outputs separated by suitable delimiters.
Consequently, a single deterministic two-way
finite-state transducer can output the preprocessing
outcomes together with all the oracle queries.
Failed preprocessing tests can be recorded by
appropriate flags.

Since the transducer halts on every input, no
configuration consisting of an internal state and
an input-head position can occur twice.
Hence its running time is linear in the input
length, and its working space is constant.
The oracle answers and preprocessing outcomes are
combined according to a fixed Boolean rule.
\end{proof}

The algorithm in Theorem~\ref{thm:reduction}
depends on the fixed subgroup $H$.
In particular, the block decomposition, the
coset representatives, the Schreier transversals,
and the images of the Schreier generators under
the diagonal isomorphisms are incorporated into
the description of the algorithm.

The theorem does not assert that these data
can be computed efficiently, or even uniformly,
from a finite generating set of $H$.
Their existence is sufficient for the stated
complexity bound.

\begin{corollary}\label{cor:time}
Let $G$ be a finitely generated self-replicating
group and let $H\leq G$ be a fixed virtually
block subgroup.
Then the following hold:
\begin{enumerate}
\item[(i)]
If the word problem in $G$ is decidable in
deterministic time $T_G(n)$, where $T_G$ is
nondecreasing, then $\MP(G,H)$ is decidable
in deterministic time
\[
O\bigl(n+T_G(Cn)\bigr),
\]
where $C\geq 1$ is a constant depending on
$G$, its generating set, and $H$.

\item[(ii)]
If the word problem in $G$ is decidable in
deterministic logarithmic space, then so is
$\MP(G,H)$.
\end{enumerate}
\end{corollary}

\begin{proof}
By Theorem~\ref{thm:reduction}, membership in
$H$ reduces in deterministic linear time to
a constant number of instances of the word
problem in $G$, each of length at most $Cn$
for some constant $C$.
Solving these instances gives the time bound
in~(i).

To prove~(ii), suppose that the word problem
in $G$ is decidable in deterministic logarithmic
space.
By Theorem~\ref{thm:reduction}, each word problem
instance can be generated by a deterministic
logarithmic-space transducer.

We simulate the word problem algorithm on
each instance without storing the instance
explicitly.
We first compute the length of the instance
by running the corresponding transducer
and counting its output letters.
During the simulation, we maintain the
position of the simulated input head.
Whenever the simulation requires an input
letter, we recompute that letter by running
the transducer again and counting its
output letters.

Since every instance has length $O(n)$,
both the simulation and the computation of
the required letters use $O(\log n)$ working
space.
The instances are processed sequentially,
reusing the working space.

As the number of instances is bounded by a
constant, their answers and the preprocessing
outcomes can be stored and combined using
constant additional space.
Hence $\MP(G,H)$ is decidable in deterministic
logarithmic space.
\end{proof}

\begin{corollary}\label{cor:branch}
Let $G\leq\Aut(X^\ast)$ be a finitely generated,
self-replicating branch group with the subgroup
induction property.
Suppose that $G$ acts tree-primitively on $X^\ast$.
Then the following hold:
\begin{enumerate}
\item[(i)]
If the word problem in $G$ is decidable in
deterministic linear time, then membership
in every fixed finitely generated subgroup
of $G$ is decidable in deterministic linear
time.

\item[(ii)]
If the word problem in $G$ is decidable in
deterministic logarithmic space, then membership
in every fixed finitely generated subgroup
of $G$ is decidable in deterministic logarithmic
space.
\end{enumerate}
\end{corollary}

\begin{proof}
By Theorem~\ref{thm:structure}, every finitely
generated subgroup of $G$ contains a block
subgroup of finite index.
Both assertions therefore follow from
Corollary~\ref{cor:time}.
\end{proof}

\begin{corollary}\label{cor:contracting}
Let $G\leq\Aut(X^\ast)$ be a finitely generated,
contracting, self-replicating branch group with
the subgroup induction property.
Suppose that $G$ acts tree-primitively on $X^\ast$.
Then membership in every fixed finitely generated
subgroup of $G$ is decidable in deterministic polynomial time and 
logarithmic space.
\end{corollary}

\begin{proof}
The word problem in every finitely generated contracting self-similar group is decidable
in deterministic polynomial time with a branch algorithm. This was first formally stated by  Nekrashevych in~\cite{nekrashevych:virtual_endomorphisms_of_groups02}, but the algorithm itself goes back to the original constructions of Grigorchuk~\cite{grigorch:burnside,grigorch:degrees}. The first author obtained the bound on the degree of polynomial complexity of this algorithm in terms of nucleus size in~\cite{savchuk:wp}. Finally, it is proved in~\cite[Proposition~11]{BFLW2020} that contracting groups also admit the solution of the word problem in logarithmic space.
The assertion now follows from Corollary~\ref{cor:branch}.
\end{proof}

\section{Application to the first Grigorchuk group and torsion GGS-groups}

Recall that the first Grigorchuk group
\[
\Gri=\langle a,b,c,d\rangle
\leq\Aut(\{0,1\}^\ast)
\]
is defined by the wreath recursions
\[
a=\sigma(1,1),\qquad
b=(a,c),\qquad
c=(a,d),\qquad
d=(1,b),
\]
where $\sigma$ is the nontrivial permutation
of $\{0,1\}$ and we adopt the left action convention again. We refer the reader to~\cite{gns00:automata} for notation related to wreath recursions in groups acting on rooted trees.

The group $\Gri$ is a finitely generated,
contracting, self-replicating regular branch
group~\cite{BGS2003}.
It has the subgroup induction property~\cite[Theorem~3]{GW2003} and acts tree-primitively
on the rooted binary tree~\cite[Corollary~4.6]{FGLN2024}.
In particular, every finitely generated subgroup
of $\Gri$ is virtually a block subgroup
\cite[Corollary~7.4]{FGLN2024}.

The word problem in $\Gri$ is decidable in deterministic linear
time~\cite{MSU2021}, and this bound holds on a multitape Turing machine.
Indeed, by~\cite[Section~3.2]{MSU2021}, the total length of all words
in the splitting tree is linear in the input length. Each level of the
tree can be stored on one work tape and reduced and split onto a second
work tape in linear time, with the two tapes alternating roles from level
to level. An independent proof for all strongly contracting groups is
given in~\cite[Theorem~3]{bondarenko:the_word_problem_and_growth_of_groups25}.

\begin{proof}[Proof of Theorem~\ref{thm:main}]
The structural properties of $\Gri$ recalled
above, together with the linear-time bound
for its word problem, yield assertion~(i)
by Corollary~\ref{cor:branch}.
Since $\Gri$ is contracting, assertion~(ii)
follows from Corollary~\ref{cor:contracting}.
\end{proof}

The same argument can be applied in the case of torsion GGS-groups. For a fixed prime $p\geq 2$ every GGS-group is defined by a non-zero vector $\be=(e_1,e_2,\ldots,e_{p-1})\in(\Z/p\Z)^{p-1}$ as the group acting on the regular rooted tree $T_p=T(X)$ for $X=\Z/p\Z$ with the following wreath recursion:
\[
a=\sigma_p(1,1,\ldots,1,1),\qquad
b=(a^{e_1},a^{e_2},\ldots,a^{e_{p-1}},b),
\]
where $\sigma_p=(0,1,\ldots,p-1)$ denotes a long cycle in $\Sym(X)$. We will denote the corresponding group as $G_{\be}=\langle a,b\rangle$. In general, the condition of the primality of $p$ can be dropped, but many results, including those in~\cite{FL2025} that we use below, depend on the fact that $p$ is prime. So we restrict our attention to this case only. 

\begin{proof}[Proof of Theorem~\ref{thm:GGS}]
By a result of Vovkivsky~\cite[Theorem~1]{vovkivsky:infinite_torsion_groups00},
$G_{\be}$ is torsion if and only if $e_1+\cdots+e_{p-1}=0$. In particular,
$\be$ is not constant, since a constant vector $(c,\ldots,c)$ with $c\neq 0$
has sum $-c\neq 0$. As recalled in Section~\ref{se:preliminaries}, $G_{\be}$
is a finitely generated, self-replicating branch group with the subgroup
induction property~\cite{FL2025} that acts tree-primitively on the $p$-ary
tree. By Theorem~\ref{thm:structure}, every finitely generated subgroup of
$G_{\be}$ is virtually a block subgroup.

Every GGS-group is generated by a bounded automaton in the sense of
Sidki~\cite{sidki:acyclic}. By a result of
Bondarenko~\cite[Theorem~3]{bondarenko:the_word_problem_and_growth_of_groups25},
the word problem in $G_{\be}$ is therefore decidable in time $O(n\log n)$ on
a multitape Turing machine. Corollary~\ref{cor:time}(i) with
$T_G(n)=n\log n$ gives the bound $O(n+Cn\log(Cn))=O(n\log n)$, which
proves~(i).

Finally, $G_{\be}$ is contracting, with nucleus
$\{a^i,b^j:0\leq i\leq p-1,\ 1\leq j\leq p-1\}$ of size
$2p-1$~\cite{malik_s:multi-EGS}. Assertion~(ii) therefore follows from
Corollary~\ref{cor:contracting}.



\end{proof}

\begin{remark}[Submonoid membership]
In a torsion group, every finitely generated submonoid is a subgroup: if $g$
has order $m$, then $g^{-1} = g^{m-1}$. Every finitely generated branch group
with the subgroup induction property is torsion~\cite{FL2025}. Hence, in the
setting of Corollary~\ref{cor:branch}, and in particular for $\Gri$ and for torsion
GGS-groups, all complexity bounds established above for membership in fixed
finitely generated subgroups also hold for membership in fixed finitely
generated submonoids.
\end{remark}

\subsection{Uniform membership problem}

The algorithms of Theorems~\ref{thm:main} and~\ref{thm:GGS} are
nonuniform in the subgroup: for each fixed finitely generated subgroup
$H$, the block subgroup $B\leq H$, its diagonal decomposition, the coset
representatives of $B$ in $H$, and the associated Schreier data are
incorporated into the algorithm as fixed data. This raises the question
of the complexity of the \emph{uniform} membership problem, in which a
finite generating set of $H$ is part of the input.

A natural approach to the uniform membership problem
is to develop an effective version of the block subgroup
theorem. However, even an effective construction of
a finite-index block subgroup would not immediately
yield an efficient uniform membership algorithm.
One would additionally need quantitative bounds on
the supporting vertices, the relevant indices, and
the complexity of evaluating the diagonal isomorphisms.

\medskip\noindent
\begin{question}~\\[-4mm]
\begin{enumerate}
\item [(a)] What is the computational complexity of the uniform
membership problem in the first Grigorchuk group and
in torsion GGS-groups? 
\item [(b)] Can the block structure of
finitely generated subgroups of the first Grigorchuk group and
of torsion GGS-groups be computed efficiently
and represented in a form suitable for uniform
membership algorithms?
\end{enumerate}
\end{question}

We note that it was announced in~\cite{GN2008} that one can find a block subgroup in a finitely generated subgroup of the first Grigorchuk group $\Gri$ algorithmically, but no explicit algorithm was published since then (private communication with Rostislav Grigorchuk). The paper~\cite{FGLN2024}, as mentioned above, does not address the algorithmic side of the question.

\subsection*{Acknowledgments}
The authors used ChatGPT to assist with preliminary brainstorming, reviewing mathematical arguments, and refining the exposition. All mathematical arguments were developed and independently verified by the authors, who take full responsibility for the contents of the manuscript.

\bibliographystyle{amsplain}
\bibliography{references}

\end{document}